\documentclass[11pt,letterpaper]{article}
\usepackage{amsmath,amsthm,amssymb,mathtools}
\usepackage[T1]{fontenc}
\usepackage{lmodern}
\usepackage{microtype}
\usepackage[hidelinks,pdfusetitle,bookmarksnumbered]{hyperref}
\newtheorem{theorem}{Theorem}
\newtheorem{lemma}[theorem]{Lemma}

\newcommand{\E}{\mathbb E}
\newcommand{\one}{\mathbf 1}
\newcommand{\Wh}{\mathsf W}
\newcommand{\norm}[1]{\lVert #1\rVert}
\newcommand{\ip}[2]{\langle #1,#2\rangle}
\DeclareMathOperator{\Tr}{Tr}
\newcommand{\Mw}{\mathcal M_n(W)}
\newcommand{\Tg}{\mathcal T}
\newcommand{\wh}{w_h}
\newcommand{\Jd}{J_d}

\newcommand{\Rad}{\mathcal R}
\newcommand{\eps}{\varepsilon}

\title{Ramsey multiplicity of odd wheels}
\author{Hao Chen\thanks{School of Mathematical Sciences, Soochow University,
Suzhou 215006, China. E-mail:
\href{mailto:chenhao@suda.edu.cn}{\texttt{chenhao@suda.edu.cn}}}}
\date{}
\begin{document}
\lefthyphenmin=2
\righthyphenmin=3
\maketitle
\vspace{-1.3em}
\begin{abstract}
A graph $H$ is \emph{common} if the minimum number
of monochromatic copies of $H$ in a red-blue edge coloring of $K_N$ is
asymptotic to the expected number when each edge is colored independently
and uniformly at random. The $n$-wheel is obtained by joining a new
vertex to every vertex of an $n$-cycle.
Hatami, Hladk\'y, Kr\'al', Norine and Razborov used flag algebras to
prove that the $5$-wheel is common, giving the first example of a common
graph of chromatic number four. Grzesik, Lee, Lidick\'y and Volec used
the same method for the $7$-wheel and suggested that every odd wheel
except $K_4$ is common. We confirm their prediction by giving a unified
proof for all odd $n\ge5$.
\end{abstract}

\section{Introduction}\label{sec:intro}

Ramsey's theorem~\cite{Ramsey} asserts that every red-blue coloring of
the edges of a sufficiently large complete graph $K_N$ contains a
monochromatic copy of any fixed graph $H$. How many such copies must
there be? Let $M(H,N)$ be the minimum number of labeled monochromatic
copies over all such colorings. We count injections from $V(H)$ into
$V(K_N)$ that map all edges of $H$ to edges of the same color, with
no restriction on nonedges.

All graphs are finite and simple with at least one edge. We write
$v(H)=|V(H)|$ and $e(H)=|E(H)|$ for the numbers of vertices and edges.
The \emph{Ramsey multiplicity constant} of $H$ is
\[
 C(H)=\lim_{N\to\infty}M(H,N)/N^{v(H)}.
\]
Averaging over the $N$-vertex subsets of $K_{N+1}$ shows that the
minimum proportion of monochromatic injections is nondecreasing in $N$.
The limit therefore exists, since the proportion of maps that are
injective tends to one. Coloring edges independently and uniformly gives
$C(H)\le 2^{1-e(H)}$. A graph is \emph{common} if equality holds.

Goodman~\cite{Goodman} proved that the triangle is common.
Erd\H os~\cite{Erdos} conjectured that all complete graphs are common,
and Burr and Rosta~\cite{Burr} extended the conjecture to all graphs.
Thomason~\cite{Thomason} disproved the former conjecture for $K_4$.
In fact, every graph containing $K_4$ is uncommon~\cite{JST}.
For many years no common graph of chromatic number four was known.

Hatami, Hladk\'y, Kr\'al', Norine and Razborov~\cite{HHKNR}
found the first example, the $5$-wheel. The \emph{$n$-wheel} $\Wh_n$ consists
of a cycle $C_n$, the \emph{rim}, and a new vertex, the \emph{hub},
adjacent to all $n$ vertices of the rim. Common graphs of arbitrarily
large chromatic number have since been constructed~\cite{KVW}.

Grzesik, Lee, Lidick\'y and Volec~\cite{GLLV} proved that $\Wh_7$ is
common. Both proofs use Razborov's flag algebra method~\cite{Raz}. Grzesik et al.~\cite[p.~909]{GLLV}
noted that a direct application of the method to $\Wh_9$ exceeded
their computational resources. They nevertheless suggested that
every odd wheel except $\Wh_3=K_4$ is common. We confirm their prediction.

\begin{theorem}\label{th:main}
For every odd $n\ge5$ we have $C(\Wh_n)=2^{1-2n}$.
\end{theorem}

Since all even wheels are common~\cite{JST,Sidorenko},
Theorem~\ref{th:main} shows that $\Wh_3$ is the only uncommon wheel.

Fix a vertex $h$ and look for red wheels with hub $h$. If the red edges
among its red neighbors form a bipartite graph, no such wheel has an
odd rim. Yet each part of the bipartition spans a blue clique. This
suggests looking for blue wheels \emph{within} the parts, allowing the
hub to change. In the proof, the two sign classes of an eigenfunction
play the role of these parts.

Section~\ref{sec:setup} reduces the problem to two estimates for the
same fourth moment. One relates it to the number of monochromatic
wheels, while the other bounds it from below independently of the rim
length. In Section~\ref{sec:proofs} we prove the first estimate for all
odd $n\ge5$ and the second in the form needed for $n\ge11$.
For $n=5,7,9$ we need finer control of the negative eigenvalues,
which we obtain in Appendix~\ref{sec:app}.

This argument includes the previously known cases $n=5,7$.
Semidefinite optimization helped us find coefficients in an earlier
argument. The present proof requires no flag algebra calculations
and can be checked by hand.

\setlength{\abovedisplayskip}{7pt plus 2pt minus 2pt}
\setlength{\belowdisplayskip}{7pt plus 2pt minus 2pt}
\setlength{\belowdisplayshortskip}{4pt plus 1pt minus 1pt}
\section{The quantitative theorem and its proof}\label{sec:setup}

\subsection{Monochromatic densities}\label{sec:densities}

We use the language of graph limits~\cite[Chapters 7--8]{Lovasz}.
A \emph{kernel} on a probability space $(\Omega,\nu)$ is a bounded
symmetric measurable real function on $\Omega^2$. A \emph{graphon}
is a $[0,1]$-valued kernel on the unit interval with Lebesgue measure.
For a kernel $W$ and independent $x_i$ of law $\nu$, define the
homomorphism density and, when $0\le W\le1$, the monochromatic density by
\[
 t(H,W)=\E\prod_{ij\in E(H)}W(x_i,x_j),\qquad
 m(H,W)=t(H,W)+t(H,1-W).
\]
Since $\Wh_n$ has $2n$ edges, the normalized wheel density
$\Mw:=2^{2n-1}m(\Wh_n,W)$ equals one at $W\equiv1/2$.
To measure the excess over one, we use the signed kernel $U=2W-1$.
Interchanging the colors simply replaces $U$ by $-U$.
Write $U_{xy}=U(x,y)$ and define the signed degree, the signed codegree
and their second moments by
\[
 d_x=\E_y U_{xy},\qquad K_{xy}=\E_z U_{xz}U_{zy},\qquad
 \eta=\E_x d_x^2,\qquad \tau=\E_{x,y} K_{xy}^2 .
\]
Thus $\eta=t(P_3,U)$, where $P_3$ is the path on three vertices,
and $\tau=t(C_4,U)$. Write $\mu=\E_x d_x$ for the signed edge density.
The next theorem quantifies the contribution of $\eta$ and $\tau$ to
the excess over the random bound in Theorem~\ref{th:main}.
\begin{theorem}\label{th:quant}
For every graphon $W$ and every odd integer $n\ge5$,
\[
 \Mw^{4/n}\ge
 \begin{cases}
  1+\tau/4+\eta, & n\ge11,\\
  1+(\tau+\eta)/16, & n=5,7,9 .
 \end{cases}
\]
\end{theorem}

\begin{proof}[Proof of Theorem~\ref{th:main} assuming Theorem~\ref{th:quant}]
Partition $[0,1]$ into $N$ intervals of equal length, one for each vertex
of a colored $K_N$. Let $W$ be one on pairs of intervals corresponding
to red edges and zero elsewhere. When we sample $v(H)$ intervals
independently, the probability of a repetition is at most $\binom{v(H)}2/N$.
Conditional on no repetition, the resulting map is a uniform injection.
Hence the proportion of monochromatic injections differs from $m(H,W)$ by
at most $\binom{v(H)}2/N$. Taking $H=\Wh_n$ and letting $N\to\infty$ gives
$C(\Wh_n)\ge2^{1-2n}$ by Theorem~\ref{th:quant}. The random coloring gives
the reverse inequality.
\end{proof}

\noindent\textit{Consequences.}
The same two moments occur in the count of monochromatic four-cycles.
In the expansion of $8m(C_4,W)$ in powers of $U$, the terms of odd degree
cancel. The four adjacent pairs of edges contribute $4\eta$ and the two
opposite pairs contribute $2\mu^2$. Thus $8m(C_4,W)=1+4\eta+2\mu^2+\tau$.
Since $\mu^2\le\eta$, we have $(8m(C_4,W)-1)/6\le\tau/4+\eta$.
For odd $n\ge11$ this yields
\[
 \Mw\ge\left(1+\frac{8m(C_4,W)-1}{6}\right)^{n/4}.
\]
For every odd $n\ge5$, the term $\tau$ alone suffices to show that
$\Mw=1$ forces $W=1/2$ almost everywhere.
Kernels act by $(Uf)(x)=\E_y U_{xy}f(y)$ on real $L^2(\nu)$, so $K=U^2$.
Write $\ip fg=\E fg$ and $\norm f_2^2=\ip ff$.
Cauchy--Schwarz gives $\norm{Uf}_2^2=\ip f{Kf}\le\sqrt\tau\norm f_2^2$.
Testing on indicators bounds the cut norm,
\[
 \norm{W-\tfrac12}_\square
 :=\sup_{S,T\ {\rm measurable}}\left|\int_{S\times T}(W-\tfrac12)\right|
 \le \tau^{1/4}/2\le(\Mw^{4/n}-1)^{1/4}.
\]
If $\Mw=1$, the integral of $W-1/2$ over every measurable rectangle
vanishes. Since rectangles determine a finite measure, this proves the claim.

The exponent $1/4$ is sharp.
For $U(x,y)=\eps f(x)f(y)$, where $f$ takes the values $1$ and $-1$ on
sets of equal measure and $0<\eps\le1$, we have
$\norm{W-\tfrac12}_\square=\eps/8$. Only edge sets of even size
with all degrees even survive the color average and integration.
The smallest nonempty ones are the $n$ four-cycles through the hub,
so $\Mw=1+n\eps^4+O_n(\eps^6)$.

\smallskip
\noindent\textit{Reduction to finite colorings.}
It is convenient to work with finite matrices whose entries satisfy
$U_{xy}^2=1$. To justify this reduction, sample $N$ independent
uniform points $x_i\in[0,1]$ and, conditional on these points, color
distinct pairs independently with red probabilities $W(x_i,x_j)$.
Let $W_N$ be the red adjacency matrix with zero diagonal and uniform
vertex law. Thus $2W_N-1$ takes values in $\{-1,1\}$ even on the diagonal.
For any fixed simple graph, conditional on sampling distinct indices,
the expected products of edge weights in $W_N,1-W_N,2W_N-1$ are the
corresponding densities in $W,1-W,U$. The collision bound above gives
convergence of the expected densities. To handle the power $4/n$,
take expectations in the finite inequality and use concavity,
$(\E\mathcal M_n(W_N))^{4/n}\ge\E[\mathcal M_n(W_N)^{4/n}]$,
before passing to the limit.

\subsection{Proof strategy and the two main lemmas}\label{sec:idea}

Fix an odd $n\ge5$. We work on a finite space $(\Omega,\nu)$ with positive
point masses and $U_{xy}=\pm1$. Vertices are independent with law $\nu$
unless stated otherwise. Subscripts on $\E$ specify the variables averaged
over. We omit them when averaging over all free variables.

\smallskip
\noindent\emph{Counting the spokes and the rim.}
Choose a hub $h$ with law $\nu$ and, independently, a uniform sign
$\sigma\in\{-1,1\}$. Then $B=1+\sigma U$ is twice the indicator of color
$\sigma$, with $+1$ denoting red. To count a wheel by a walk around
its rim, we split the weight of each spoke equally between the two
rim edges meeting it. This gives the symmetric kernel
\begin{equation}\label{eq:neighborhood}
 \wh(x)=\sqrt{B_{hx}},\qquad S=S_{h,\sigma}=M_{\wh} B M_{\wh},
 \qquad S(x,y)=\wh(x)B_{xy}\wh(y),
\end{equation}
where $M_f$ denotes multiplication by $f$. Thus $\wh$ equals $\sqrt2$
on the $\sigma$-neighborhood of $h$ and zero elsewhere. We suppress
$\sigma$ in $B$ and $\wh$. At each rim vertex $x_i$ the two factors
$\wh(x_i)$ multiply to $B_{hx_i}$. With $x_{n+1}=x_1$ we obtain
\[
 \Tr(S^n)=\E_{x_1,\ldots,x_n}\prod_{i=1}^n B_{hx_i}B_{x_ix_{i+1}},
 \qquad \E_{h,\sigma}\Tr(S^n)=\tfrac12\,4^n m(\Wh_n,W)=\Mw .
\]
Here $\Tr$ is the usual matrix trace. In the orthonormal basis of
normalized point indicators, the matrix of a kernel $B$ has entries
$\sqrt{\nu(x)\nu(y)}B_{xy}$, so $\Tr(B^2)=\E_{x,y}B_{xy}^2$.

We obtain the negative part $B_-$ of $B$ by replacing each eigenvalue
$\lambda$ by $\max\{-\lambda,0\}$ in an orthonormal eigenbasis.
We write $B\succeq C$ if $\ip f{Bf}\ge\ip f{Cf}$ for all $f$. This implies
$\Tr(B_-^r)\le\Tr(C_-^r)$ for $r>0$ by the min--max principle~\cite[Chapter 4]{HJ}.

\smallskip
\noindent\emph{Why the fourth moment?}
Let $\rho$ and $\beta$ be the largest eigenvalues of $S$ and $S_-$.
Both depend on $(h,\sigma)$. Since $S$ has nonnegative entries,
$|\ip f{Sf}|\le\ip{|f|}{S|f|}$, so $\rho$ is its operator norm and
$\beta\le\rho$. Since $n$ is odd, negative eigenvalues can offset
the contribution $\rho^n$. The fourth power is convenient because
$\Tr(S^4)$ is the mean square of the kernel of $S^2$, which counts
two-step walks in the neighborhood. For each negative eigenvalue
$\lambda$, we thus use $|\lambda|^n\le\beta^{n-4}|\lambda|^4$ to obtain
\begin{equation}\label{eq:trace}
 \Tr(S^n)\ge\rho^n-\beta^{n-4}\Tr(S_-^4),\qquad
 \Tr(S^n)\ge0 .
\end{equation}
The second bound follows from the walk count. If $\beta\le9\rho/10$ and
$n\ge11$, then $(9/10)^{n-4}<1/2$, giving
\[
 \Tr(S^n)\ge \rho^{n-4}\bigl(\rho^4-\tfrac12\Tr(S_-^4)\bigr).
\]
Under the same assumption on $\beta$, we may replace $1/2$ by $9/10$
for every $n\ge5$. In either case the expression in parentheses no
longer involves $n$.

The factor $\rho^{n-4}$ still depends on the hub and color. Since
$(\rho^n)^{4/n}=\rho^4$, we use a tangent to $t^{4/n}$ to compare
the two moments after averaging. When $\beta$ is close to $\rho$,
even the local bound above can fail. This is where we count wheels
of the opposite color.

\begin{lemma}[Comparison with odd traces]\label{le:avg}
For odd $n\ge5$ and $\kappa=9/10$,
\[
 \E\bigl[\rho^4-\kappa\Tr(S_-^4)\bigr]\le\max\{1,\Mw^{4/n}\}.
\]
For odd $n\ge11$ the inequality also holds with $\kappa=1/2$.
\end{lemma}

It remains to bound the left side from below. For $\kappa=1/2$ we may
include all eigenvalues other than the leading one in the error term,
using $\Tr(S_-^4)\le\Tr(S^4)-\rho^4$ (Section~\ref{sec:long}).
For $\kappa=9/10$ we avoid this loss by estimating the negative
part directly (Appendix~\ref{sec:app}).

\begin{lemma}[Fourth moment bounds]\label{le:mom}
On every finite space as above,
\begin{align*}
 \textup{(i)}\quad \E\bigl[\rho^4-\tfrac12\Tr(S_-^4)\bigr] &\ge1+\tau/4+\eta,\\
 \textup{(ii)}\quad \E\bigl[\rho^4-\tfrac9{10}\Tr(S_-^4)\bigr] &\ge1+(\tau+\eta)/16 .
\end{align*}
\end{lemma}

\begin{proof}[Proof of Theorem~\ref{th:quant}]
Since $K_{xx}=1$ on our finite space, $\tau>0$. Both bounds in
Lemma~\ref{le:mom} exceed one, so the maximum in Lemma~\ref{le:avg}
is $\Mw^{4/n}$. Use part~\textup{(i)} for $n\ge11$ and part~\textup{(ii)}
for $n=5,7,9$, then apply the reduction in Section~\ref{sec:densities}.
\end{proof}

\section{Proofs of the main lemmas}\label{sec:proofs}

\subsection{Averaging over the two colors}\label{sec:avg}

We first prove Lemma~\ref{le:avg}. If $\beta$ is close to $\rho$,
the odd trace at $h$ may be small even when $\rho$ is large.
We will compensate for this loss by counting wheels of color $-\sigma$,
allowing the hub to vary. The following lemma measures the gain.
We prove it in Section~\ref{sec:transfer}.

\begin{lemma}[Change of color]\label{le:transfer}
Fix $(h,\sigma)$ with $\beta>9\rho/10$ and put
$\ell=\beta-(1+1/n)(\rho-\beta)>0$. For every nondecreasing convex
function $\varphi$ on $[0,\infty)$ vanishing on $[0,1]$,
\[
 \E_{x\sim\nu}\varphi\bigl(\Tr(S_{x,-\sigma}^n)\bigr)
 \ge\tfrac12\varphi(\ell^n).
\]
\end{lemma}

\begin{proof}[Proof of Lemma~\ref{le:avg}]
\emph{How to average.}
Put $\gamma=4/n$ and $L=\max\{1,\Mw\}$. A pointwise upper bound
by $t^\gamma$ at $t=\Tr(S^n)$ can fail even for a complete bipartite
neighborhood, where $t=0$. The tangent $\Tg$ to $t^\gamma$ at $L$
allows us to use large traces in one color to compensate for small
traces in the other.

Indeed, $\Tg$ is affine, so its average at the local traces is
$\Tg(\Mw)$. For $t>L$ we subtract the excess of $\Tg(t)$ over
$t^\gamma$ and add back the average of this excess in the opposite
color. More precisely, set
\[
 \Tg(t)=(1-\gamma)L^\gamma+\gamma L^{\gamma-1}t,\qquad
 \varphi(t)=
 \begin{cases}
  0 & (t\le L),\\
  \Tg(t)-t^\gamma & (t>L).
 \end{cases}
\]
For $t>L$, $\varphi'(t)=\gamma(L^{\gamma-1}-t^{\gamma-1})$ increases from zero.
Thus $\varphi$ is convex and nondecreasing, and it vanishes on $[0,1]$
because $L\ge1$. Hence Lemma~\ref{le:transfer} applies to $\varphi$.
For each fixed hub and color we will prove
\begin{equation}\label{eq:compare}
 \rho^4-\kappa\Tr(S_-^4)
 \le\Tg\bigl(\Tr(S^n)\bigr)-\varphi\bigl(\Tr(S^n)\bigr)
   +\E_x\varphi\bigl(\Tr(S_{x,-\sigma}^n)\bigr).
\end{equation}
Indeed, averaging over $(h,\sigma)$ cancels the last two terms,
since $(x,-\sigma)$ has the same distribution as $(h,\sigma)$.
This leaves $\Tg(\Mw)\le\Tg(L)=L^\gamma$, as desired.

\smallskip
\noindent\emph{Reduction to the endpoint $t=0$.}
The function $\Tg-\varphi$ follows the tangent up to $L$ and
$t^\gamma$ thereafter. It is concave and at least $t^\gamma$.
If $\Tr(S^n)\ge\rho^n$, this already proves~\eqref{eq:compare}.
Otherwise the deficit $\rho^n-\Tr(S^n)$ gives a lower bound on the
negative fourth moment, which enters the left side with a minus sign.
Indeed, by~\eqref{eq:trace} we have $\beta>0$ and
\[
 \rho^4-\kappa\Tr(S_-^4)
 \le\rho^4-\frac{\kappa}{\beta^{n-4}}\bigl(\rho^n-\Tr(S^n)\bigr).
\]
Keeping the hub and color fixed, we replace the local trace by a
variable $t$. The opposite-color term is then constant, and it suffices to prove
\[
 \rho^4-\frac{\kappa}{\beta^{n-4}}(\rho^n-t)
 \le \Tg(t)-\varphi(t)+\E_x\varphi\bigl(\Tr(S_{x,-\sigma}^n)\bigr)
 \qquad(0\le t\le\rho^n).
\]
Since the left side is affine in $t$ and the right side is concave,
it suffices to check the endpoints. At $t=\rho^n$ the bound follows from
$\Tg(t)-\varphi(t)\ge t^\gamma$. At $t=0$ we need
\begin{equation}\label{eq:zero}
 \rho^4\bigl(1-\kappa(\rho/\beta)^{n-4}\bigr)
 \le \Tg(0)+\E_x\varphi\bigl(\Tr(S_{x,-\sigma}^n)\bigr).
\end{equation}

\noindent\emph{Using the other color.}
For $\beta\le9\rho/10$ the left side is nonpositive,
since $(9/10)^{n-4}\le\kappa$ in both cases of Lemma~\ref{le:avg}.
Otherwise Lemma~\ref{le:transfer} gives a lower bound of
$\Tg(0)+\varphi(\ell^n)/2$ on the right.
To eliminate $L$, double this lower bound and use the fact that the
average of $\Tg$ at $0,0,t$ is $\Tg(t/3)$. For $t\ge L$ this gives
\[
 2\Tg(0)+\varphi(t)
 =2\Tg(0)+\Tg(t)-t^\gamma
 =3\Tg(t/3)-t^\gamma\ge(3^{1-\gamma}-1)t^\gamma .
\]
At $t=\max\{L,\ell^n\}$ we have $\varphi(t)=\varphi(\ell^n)$ and
$t^\gamma\ge\ell^4$. Hence the right side of~\eqref{eq:zero} is at
least $(3^{1-\gamma}-1)\ell^4/2$.

\smallskip
\noindent\emph{The two constants.}
Write $u=1-\beta/\rho\in[0,1/10)$ for the relative gap. Since
$\ell/\rho=1-(2+1/n)u$, dividing by $\rho^4$ reduces the proof to
\begin{equation}\label{eq:scalar}
 1-\kappa(1-u)^{4-n}\le
 \tfrac12(3^{1-4/n}-1)\bigl(1-(2+1/n)u\bigr)^4 .
\end{equation}
For fixed $u,\kappa$ the left side is nonincreasing and the right side
increasing in $n$. It suffices to check the smallest $n$ in each range.

For $n=5$ and $\kappa=9/10$, $3^{1/5}\ge6/5$ suffices, as Bernoulli's inequality gives
\[
 1-\tfrac9{10}(1-u)^{-1}
 \le\frac{1-9u}{10}\le\frac{1-44u/5}{10}
 \le\frac{(1-11u/5)^4}{10}.
\]
At $n=11$ and $\kappa=1/2$, replacing $3^{7/11}$ by two would make
the bound fail for small positive $u$. We retain an extra $1/88$ to
control the linear term below. Bernoulli's inequality gives
$(1+1/176)^{-11}\ge1-11/176$, so
\[
 (2+1/88)^{11}\le\frac{2^{11}}{1-11/176}=2^{11}\cdot16/15<3^7 .
\]
Multiplying~\eqref{eq:scalar} by two and using $3^{7/11}-1\ge89/88$
and $2+1/11\le21/10$, we need the following sum to be at least two.
The first three terms of the series for $(1-u)^{-7}$ and the bound
$(1-x)^4\ge1-4x+5x^2$ for $0\le x\le1/4$ give
\begin{align*}
 (1-u)^{-7}+\tfrac{89}{88}(1-21u/10)^4
 &\ge 1+7u+28u^2+\tfrac{89}{88}(1-42u/5+441u^2/20)\\
 &\ge 2+\tfrac1{88}-\tfrac32u+50u^2
 \ge 2+\tfrac1{88}(1-66u)^2 .
\end{align*}
This proves~\eqref{eq:zero} and hence~\eqref{eq:compare}.
\end{proof}

\subsection{Wheels in the opposite color}\label{sec:transfer}

\begin{proof}[Proof of Lemma~\ref{le:transfer}]
In the bipartite example from the introduction, each part spans a
clique in the opposite color. Here the two sign classes of an
eigenfunction take the place of the parts. The gap $\rho-\beta$
controls the weight of edges of the original color within them.
We first determine how many wheels we can still count when some
edges of a clique are missing.

\smallskip
\noindent\emph{Counting in a dense color.}
For any kernel $0\le V\le1$ on a finite probability space,
let $q=t(K_2,1-V)$ be its missing edge density. We claim that
\begin{equation}\label{eq:dense}
 q\le1/6\quad\Longrightarrow\quad t(\Wh_n,V)\ge (1-2q)^{n+1}.
\end{equation}
We include the argument (see also~\cite{IKY,Kim}).
For the proof of~\eqref{eq:dense} only, use~\eqref{eq:neighborhood} with
$V$ in place of $B$. Thus $\wh(x)=\sqrt{V_{hx}}$, $S=M_{\wh}VM_{\wh}$
and $d_h^V=\norm{\wh}_2^2=\E_xV_{hx}$. Let $r_h$ be the largest eigenvalue of $S$.

A single edge in the neighborhood of $h$ forms a triangle with $h$.
Thus testing $S$ on $\wh$ relates the leading eigenvalue to a count
we can estimate from the edge density alone. Multiplying
$V_{hy}V_{xy}\ge V_{hy}+V_{xy}-1$ by $V_{hx}$ and integrating gives
\[
 \E_h d_h^V r_h\ge \E_h\ip{\wh}{S\wh}=t(K_3,V)
 \ge 2\E_h(d_h^V)^2-(1-q)\ge(1-q)(1-2q).
\]
Jensen's inequality with weights $d_h^V/(1-q)$ yields
$\E_h r_h^n\ge\E_h d_h^V r_h^n\ge(1-q)(1-2q)^n$.
For the negative eigenvalues, we compare the neighborhood with a
clique. Adding back the missing edges gives
$S+M_{\wh}(1-V)M_{\wh}$, a positive semidefinite kernel $\wh(x)\wh(y)$.
Thus $\Tr(S_-^2)\le\E_{x,y}(1-V_{xy})^2\le q$ by min--max,
so $\Tr(S_-^n)\le q^{n/2}$. Consequently
\[
 t(\Wh_n,V)=\E_h\Tr(S^n)
 \ge (1-q)(1-2q)^n-q^{n/2}\ge(1-2q)^{n+1}.
\]
The last step uses $q^{1/2-1/n}\le(1/6)^{3/10}<2/3\le1-2q$.

\smallskip
\noindent\emph{The two sign classes.}
Return to the fixed $(h,\sigma)$ of the lemma and take a unit eigenfunction
$Sf=-\beta f$. For $j=\pm1$ let $f_j=\max\{jf,0\}$, supported on the class
$\{x:jf(x)>0\}$. Put $b_j=\ip{\wh}{f_j}$.
In passing from $f$ to $|f|$, only the cross terms in the quadratic
form change sign. Adding the two forms therefore isolates the edges
within the classes. Using $\ip f{Sf}=-\beta$ and $\ip{|f|}{S|f|}\le\rho$,
we obtain
\begin{align*}
 \beta&\le 2\ip{\wh f_+}{B(\wh f_-)}
 \le4b_+b_-\le\ip{\wh}{|f|}^2\le2,\\
 2\sum_j\ip{\wh f_j}{B(\wh f_j)}
 &=\ip{|f|}{S|f|}+\ip f{Sf}\le\rho-\beta .
\end{align*}
The first line ensures that both $b_j$ are positive. The second
shows that little weight lies on edges within the classes when
$\beta$ is close to $\rho$.

To interpret the second line as a density estimate, give class $j$
the probability law $d\nu_j=(\wh f_j/b_j)d\nu$, using the weight
$\wh f_j$ at each endpoint. Write $t_{\nu_j}$ for densities under
this law. Then $q_j=t_{\nu_j}(K_2,B/2)$ is the density of the original
color, hence the missing edge density for the opposite color
in~\eqref{eq:dense}.

We must also control how much $\nu_j$ can concentrate on a set of
small $\nu$-measure. On class $j$ the eigenvalue equation gives
$\beta f_j=S f_{-j}-S f_j\le2\wh b_{-j}$. It follows that
\[
 s_j\,\frac{d\nu_j}{d\nu}=\frac{\beta\wh f_j}{b_{-j}}
 \le2\wh^2\le4,\qquad\text{where}\quad s_j=\beta b_j/b_{-j}.
\]
Thus $\nu(\{x:jf(x)>0\})\ge s_j/4$. In $s_jq_j$ the normalization
is the same for both signs, since $s_j/b_j^2=\beta/(b_+b_-)$.
The bounds on the two quadratic forms now give
\begin{equation}\label{eq:weights}
 \frac{s_++s_-}2\ge\sqrt{s_+s_-}=\beta,\qquad
 \sum_j s_j q_j=\frac{\beta}{2b_+b_-}\sum_j\ip{\wh f_j}{B(\wh f_j)}
 \le\rho-\beta .
\end{equation}

\noindent\emph{Returning to the original vertex law.}
Assume $q_j\le1/6$. Sample the hub $x$ according to $\nu_j$. The rim
vertices in $\Tr(S_{x,-\sigma}^n)$ still have law $\nu$, so we use
$d\nu\ge(s_j/4)d\nu_j$ at each of them. The kernel for the opposite
color is $2(1-B/2)$. The $2n$ edges therefore contribute a factor
$2^{2n}=4^n$, and~\eqref{eq:dense} gives
\[
 \E_{x\sim\nu_j}\Tr(S_{x,-\sigma}^n)
 \ge 4^n(s_j/4)^n t_{\nu_j}(\Wh_n,1-B/2)
 \ge s_j^n(1-2q_j)^{n+1}.
\]
The estimate in~\eqref{eq:weights} controls the sum of the $s_jq_j$.
To use it, take $n$th roots and apply
$(1-2q_j)^{1+1/n}\ge1-2(1+1/n)q_j$. Define
$a_j=s_j(1-2(1+1/n)q_j)$ for both signs. Then
\[
 (a_++a_-)/2=(s_++s_-)/2-(1+1/n)\textstyle\sum_j s_jq_j
 \ge\beta-(1+1/n)(\rho-\beta)=\ell .
\]
The average here involves both signs, although~\eqref{eq:dense}
requires $q_j\le1/6$. This is where we use the vanishing of $\varphi$
on $[0,1]$. Only classes with $a_j>1$ contribute to the lower bound
below. For these, $s_j>1$ and $q_j\le1/6$, since
$q_j>1/6$ would give $a_j<4s_jq_j\le4(\rho-\beta)<4\beta/9\le8/9$.

On each retained class the mean trace is therefore at least $a_j^n$.
We now change the law of the hub as well. Since the classes are
disjoint and $d\nu\ge d\nu_j/4$ on each, Jensen's inequality first
within each class and then over the two signs gives
\[
 \E_x\varphi\bigl(\Tr(S_{x,-\sigma}^n)\bigr)
 \ge\tfrac14\sum\nolimits_{j:a_j>1}\varphi(a_j^n)
 \ge\tfrac12\varphi(\ell^n).
\]
For the second step, $t\mapsto\varphi(\max\{t,0\}^n)$ is convex, nondecreasing
and zero for $t\le1$.
\end{proof}

\subsection{The fourth moment for long rims}\label{sec:long}

We turn to Lemma~\ref{le:mom}\textup{(i)}. In this case we can
replace the negative fourth moment by the sum of all fourth powers
apart from $\rho^4$. Indeed, $\Tr(S_-^4)\le\Tr(S^4)-\rho^4$, so
it suffices to prove
\begin{equation}\label{eq:target}
 3\E\rho^4-\E\Tr(S^4)\ge 2+\tau/2+2\eta .
\end{equation}
Both terms can be studied through $S^2$. A two-step walk from $x$
to $y$ in the $\sigma$-neighborhood of $h$ has an intermediate vertex
$r$ joined to all three of $h,x,y$ in color $\sigma$. Let $F$ be eight
times the probability that a random $r$ has this property, and let
$T$ be the signed triple codegree. Thus
\begin{align*}
 T(h,x,y)&=\E_r U_{hr}U_{xr}U_{yr},\\
 F(h,x,y,\sigma)&=\E_r B_{hr}B_{xr}B_{yr}
 =1+K_{hx}+K_{hy}+K_{xy}+\sigma(d_h+d_x+d_y+T).
\end{align*}
Composing the kernel in~\eqref{eq:neighborhood} with itself gives
\[
 S^2(x,y)=\wh(x)\wh(y)\E_r B_{xr}\wh(r)^2 B_{ry}
          =\wh(x)\wh(y)F .
\]
When we square this kernel, the two endpoint weights become
$B_{hx}B_{hy}$. We incorporate them into the notation by writing
$[f,g]=\E_{h,x,y,\sigma} B_{hx}B_{hy}fg$ for real functions $f,g$ of
$(h,x,y,\sigma)$. Then
\[
 \E\Tr(S^4)=\E_{h,x,y,\sigma} \bigl(S^2(x,y)\bigr)^2
           =\E_{h,x,y,\sigma} B_{hx}B_{hy}F^2=[F,F].
\]

\noindent\emph{A rank-one approximation.}
The difference $\Tr(S^4)-\rho^4$ is the sum of the squares of the
eigenvalues of $S^2$ after omitting one copy of the largest. To
bound this difference, we approximate $S^2$ by a kernel of rank at
most one. Simply replace $F$ by a real function $G=G(h,x,\sigma)$
independent of $y$. For fixed $h,\sigma$ the kernel then factors
as $(\wh G)(x)\wh(y)$. The mean squared error $[F-G,F-G]$ gives
\begin{equation}\label{eq:test}
 \E\rho^4\ge \Rad(G):=[F,F]-[F-G,F-G]=2[F,G]-[G,G].
\end{equation}
Indeed, the operator norm of $S^2$ is $\rho^2$, so
\begin{align*}
 2\ip{\wh G}{S^2\wh}-\norm{\wh G}_2^2\norm{\wh}_2^2
 &\le 2\rho^2\norm{\wh G}_2\norm{\wh}_2-\norm{\wh G}_2^2\norm{\wh}_2^2\\
 &=\rho^4-\bigl(\rho^2-\norm{\wh G}_2\norm{\wh}_2\bigr)^2\le\rho^4 .
\end{align*}
Averaging the left side over $h,\sigma$ gives $2[F,G]-[G,G]$.
We use this bound with~\eqref{eq:G} below and with~\eqref{eq:shortG}
in Appendix~\ref{sec:app}.

\begin{proof}[Proof of Lemma~\ref{le:mom}\textup{(i)}]
\emph{Choosing $G$.}
By~\eqref{eq:target} and~\eqref{eq:test} we need a lower bound on
\[
 3\Rad(G)-[F,F]=2[F,F]-3[F-G,F-G]=[F,6G-F]-3[G,G].
\]
The middle expression shows the cost of the approximation, and the
last suggests how to choose $G$. We keep $1+K_{hx}$ from $F$ since
it is independent of $y$. The degree terms involve $d_y$, but
symmetry in $x,y$ gives
$[F,\sigma(d_h+d_x+d_y)]=[F,\sigma(d_h+2d_x)]$.
To cancel these terms in $[F,6G-F]$ we therefore take
\begin{equation}\label{eq:G}
 G(h,x,\sigma)=1+K_{hx}+\frac{\sigma}{6}(d_h+2d_x).
\end{equation}
Since $[F,5K_{hx}-K_{hy}]=4[F,K_{hx}]$, we obtain
\begin{equation}\label{eq:cancel}
 3\Rad(G)-[F,F]=[F,5+4K_{hx}-K_{xy}-\sigma T]-3[G,G].
\end{equation}

\noindent\emph{What survives the cancellation.}
Write $c_x=\E_y U_{xy}K_{xy}$ for the signed triangle density at $x$,
and put $I=\E T^2$. Below, $\one$ is the constant function one,
$d^2$ is the pointwise square and $(Ud)(x)=\E_y U_{xy}d_y$.
We group the terms in~\eqref{eq:cancel} so that the last two lines
can be estimated by completing squares in $Ud$ and $c$, respectively.
This gives
\begin{align}
 3\Rad(G)-[F,F]
 & =2+\tfrac{355}{12}\eta+\tfrac{23}{3}\mu^2
       +4\tau-I-[T,T] \notag\\
 &\quad +8\norm{Ud}_2^2-\tfrac83\ip{d^2}{Ud}-\tfrac1{12}\E d_x^4 \notag\\
 &\quad +4\norm c_2^2+\ip{21d+4\mu\one}c .\label{eq:groups}
\end{align}
We verify this identity in Section~\ref{sec:products}. The key point
in deducing~\eqref{eq:target} is that we need only $\tau/2$ from
$4\tau-I-[T,T]$. The rest will strengthen the quadratic term in $c$.

\smallskip
\noindent\emph{Keeping half of $\tau$.}
Expanding $T^2$ with independent vertices $r,s$ and integrating out
$h,x,y$ gives $I=\E_{r,s}K_{rs}^3\le\tau$. Also
$[T,T]=\E(1+U_{hx}U_{hy})T^2\le2I$.
By Cauchy--Schwarz $c_x^2\le\E_y K_{xy}^2$, so
\[
 4\tau-I-[T,T]\ge\tau\ge\tfrac12\tau+\tfrac12\norm c_2^2 .
\]
This leaves the required $\tau/2$ and raises the coefficient of $\norm c_2^2$ to $9/2$.

\smallskip
\noindent\emph{Keeping twice $\eta$.}
We complete the square in $Ud$ in the second line of~\eqref{eq:groups}
and use $|d_x|\le1$ to bound the remaining fourth power. This gives
\[
 8\norm{Ud-d^2/6}_2^2-\tfrac{11}{36}\E d_x^4\ge-\tfrac{11}{36}\eta .
\]
Since $355/12-11/36\ge117/4$, it remains to control the terms in $c$.
Completing the square once more gives
\[
 \tfrac92\norm c_2^2+\ip{21d+4\mu\one}c
 \ge-\tfrac1{18}\norm{21d+4\mu\one}_2^2
 =-\tfrac1{18}(441\eta+184\mu^2).
\]
Thus $3\Rad(G)-[F,F]\ge 2+\tau/2+19\eta/4-23\mu^2/9$.
Since $\mu^2\le\eta$, the last two terms give at least $2\eta$.
This proves~\eqref{eq:target}.
\end{proof}

\subsubsection{Verification of the fourth moment identity}\label{sec:products}

We now verify~\eqref{eq:groups} by expanding the brackets
in~\eqref{eq:cancel}. It is useful to keep track of three terms
that cancel here but recur in the appendix,
\[
 J_1=\E T U_{hx}K_{xy},\qquad J_2=\E T U_{hx}K_{hx},\qquad
 \Jd=\E T U_{hx}U_{hy}d_h .
\]
The indices $1,2$ count how many vertex labels the pairs indexing $U$
and $K$ have in common. The subscript $d$ indicates a degree.

\noindent\emph{Evaluating a bracket.}
Each entry is the bracket of its row and column, with an upper bound
in the last entry. Expand the weight $B_{hx}B_{hy}$ and average over
$\sigma$. This leaves $1+U_{hx}U_{hy}$ for an even power of $\sigma$
in the product and $U_{hx}+U_{hy}$ for an odd power. Then integrate
one vertex at a time.
\begin{center}
\small
\setlength{\arraycolsep}{3.5pt}
\renewcommand{\arraystretch}{1.22}
$\begin{array}{c|cccccc}
 &1&K_{hx}&K_{xy}&\sigma d_h&\sigma d_x&\sigma T\\ \hline
 1&1+\eta&\eta+\ip dc&\eta+\tau&2\eta&\eta+\mu^2&2\ip dc\\
 K_{hx}&&\tau+\Jd&\norm{Ud}_2^2+J_1&\ip dc+\ip{d^2}{Ud}&\ip dc+\norm{Ud}_2^2&J_2+J_1\\
 K_{xy}&&&\tau+I&2\norm{Ud}_2^2&\ip{d^2}{Ud}+\norm{Ud}_2^2&2J_1\\
 \sigma d_h&&&&\eta+\E d_x^4&\mu^2+\ip{d^2}{Ud}&\ip{d^2}{Ud}+\Jd\\
 \sigma d_x&&&&&\eta+\ip{d^2}{Ud}&\ip{d^2}{Ud}+J_2\\
 \sigma T&&&&&&{}\le2I
\end{array}$
\end{center}
Interchanging $x,y$ supplies the remaining entries except for
\[
 {}[K_{hx},K_{hy}]=\norm{Ud}_2^2+\norm c_2^2,\quad
 {}[K_{hx},\sigma d_y]=\mu\E c_x+\norm{Ud}_2^2,\quad
 [\sigma d_x,\sigma d_y]=\mu^2+\norm{Ud}_2^2 .
\]
For example, expanding $T$ gives $J_1=\E U_{xr}K_{xr}U_{yr}K_{xy}$,
the mixed term in $[K_{hx},K_{xy}]$. For the first extra entry,
condition on $h$ to get
\[
 {}[K_{hx},K_{hy}]=
 \E_h\bigl((\E_x K_{hx})^2+(\E_x U_{hx}K_{hx})^2\bigr)
 =\norm{Ud}_2^2+\norm c_2^2.
\]

\noindent\emph{The last column.}
Integrating out $y$ gives $\E TU_{hx}=\E_r d_r\,\E_{h,x}U_{hr}U_{xr}U_{hx}
=\ip dc$. By symmetry of $T$,
\[
 [K_{hx},\sigma T]=\E K_{hx}(U_{hx}+U_{hy})T=J_2+J_1,\qquad
 [K_{xy},\sigma T]=2J_1 .
\]
Averaging $T$ over $x,y$ gives $\E_r U_{hr}d_r^2$, so
$\E d_h T=\E d_xT=\ip{d^2}{Ud}$. The other part of the weight
contributes $\Jd$ for $d_h$. For $d_x$, integrate out $y$ and exchange $x,r$,
\[
 \E d_x U_{hx}U_{hy}T
 =\E_{h,x,r}d_x U_{hx}U_{hr}U_{xr}K_{hr}
 =\E_{h,x,r}d_r U_{hr}U_{hx}U_{xr}K_{hx}=J_2 .
\]

\noindent\emph{Collecting terms.}
To see why the coefficient four in~\eqref{eq:cancel} matters, keep
only the coefficients of $\Jd,J_2,J_1$ in that order.
\[
\begin{array}{c|rrr}
 &\Jd&J_2&J_1\\ \hline
 {}[F,K_{hx}]&1&1&2\\
 {}[F,K_{xy}]&0&0&4\\
 {}[F,\sigma T]&1&4&4\\
 {}[G,G]&1&0&0
\end{array}
\qquad
 4(1,1,2)-(0,0,4)-(1,4,4)-3(1,0,0)=(0,0,0).
\]
For instance, $[F,K_{hx}]$ receives $\Jd$ from $[K_{hx},K_{hx}]$,
$J_1$ from $[K_{xy},K_{hx}]$ and $J_2+J_1$ from $[\sigma T,K_{hx}]$.
Using the first row of the bracket table and symmetry in $x,y$, we get $[F,1]=1+8\eta+2\mu^2+4\ip dc+\tau$.
Collecting all contributions yields
\begin{align*}
 {}[F,5+4K_{hx}-K_{xy}-\sigma T]
 &=5+43\eta+10\mu^2+7\tau+10\norm{Ud}_2^2+4\norm c_2^2\\
 &\quad+\ip{30d+4\mu\one}c-\ip{d^2}{Ud}+3\Jd-I-[T,T],\\
 3[G,G]&=3+\tfrac{161}{12}\eta+\tfrac73\mu^2+3\tau+2\norm{Ud}_2^2\\
 &\quad+9\ip dc+\tfrac53\ip{d^2}{Ud}+\tfrac1{12}\E d_x^4+3\Jd .
\end{align*}
Subtracting gives~\eqref{eq:groups}.

\section*{Declaration of AI use}
In October, the author discussed the problem with ChatGPT-6 Sol
and obtained a proof for all sufficiently large odd $n$. After studying
that proof, the author asked ChatGPT-6 Astra to explore several moment
bounds. This led to a proof for all odd $n>881$. After further
discussions and revisions to the prompts, ChatGPT produced a proof
for all odd $n\ge17$. In that version, the argument for odd $n\ge19$
was short, but the case $n=17$ alone took 60 pages.
In December, ChatGPT-6.3 Astra substantially simplified the argument
and extended it to every odd $n\ge5$.

The author discussed proof strategies with AI systems and used them
to generate parts of the proof involving lengthy calculations and to
carry out a formal verification of the proof in Lean.
The author takes full responsibility for the correctness of the paper.

\pdfbookmark[1]{References}{refs}

\appendix
\section{The rims of length five, seven and nine}\label{sec:app}

\begin{proof}[Proof of Lemma~\ref{le:mom}\textup{(ii)}]
With coefficient $9/10$ we estimate the negative fourth moment
directly. The main point is to keep the mixed term $J_1$ until we
compare the two estimates. We will prove
\begin{align}
 \tfrac9{10}\E\Tr(S_-^4)
 &\le \tfrac{29}{16}\tau+\tfrac83\eta
       +\tfrac34 I+2J_1+6\norm{Ud}_2^2, \label{eq:minus}\\
 \E\rho^4 &\ge 1+\tfrac{15}8\tau+\bigl(\tfrac83+\tfrac1{16}\bigr)\eta
       +\tfrac34 I+2J_1+6\norm{Ud}_2^2 . \label{eq:plus}
\end{align}
The last three terms are identical, so subtraction gives
$1+(\tau+\eta)/16$ without any separate estimate on $J_1$.

\smallskip
\noindent\emph{Reducing the negative moment to a quadratic expression.}
Put $\Pi=(\sigma U)_-$. As the constant kernel $1$ is positive
semidefinite, $B\succeq-\Pi$ and $S\succeq-M_{\wh}\Pi M_{\wh}$.
To isolate the dependence on $h$, write $M_{\wh}^2=\mathrm{Id}+\sigma D_h$,
where $D_h=M_{U(h,\cdot)}$. Set $X=\sigma\Pi^{1/2}D_h\Pi^{1/2}$, so
$-\Pi\preceq X\preceq\Pi$. By min--max and cyclicity,
\[
 \Tr(S_-^4)\le\Tr((M_{\wh}\Pi M_{\wh})^4)
 =\Tr((\Pi^{1/2}M_{\wh}^2\Pi^{1/2})^4)=\Tr((\Pi+X)^4).
\]

Each occurrence of $X$ introduces a factor $U_{hx}$ for some $x$.
Thus the linear and quadratic terms average over $h$ to expressions
in $d$ and $K$. To avoid higher codegrees, we cancel the cubic and
quartic terms before averaging by adding the nonnegative trace
\[
 \Tr\big((\Pi-X)(X+b\Pi)(X+(5-2b)\Pi)(X+b\Pi)\big),
 \qquad b=3/13 .
\]
Indeed, $\Pi-X$ and $X+(5-2b)\Pi$ are positive semidefinite.
The product of the last three factors is also positive semidefinite,
since the outer two coincide and are self-adjoint. The trace of
the product of two positive semidefinite matrices is nonnegative.
The minus sign in $\Pi-X$ cancels the quartic term. The choice
$5-2b$ makes the coefficient of $\Tr(\Pi X^3)$ equal to
$4+1-2b-(5-2b)=0$. The coefficients of $\Tr(\Pi^2X^2)$ and
$\Tr(\Pi X\Pi X)$ are $4(1-b)^2$ and $7-2b-b^2$.
The latter trace is at most the former by Cauchy--Schwarz. Thus
\begin{align*}
 \Tr(S_-^4)\le{}&
 (1+5b^2-2b^3)\Tr(\Pi^4)+(4+10b-8b^2+2b^3)\Tr(\Pi^3X)\\
 &+(11-10b+3b^2)\Tr(\Pi^2X^2).
\end{align*}
In an orthonormal eigenbasis $Uf_i=\lambda_i f_i$, put
$\pi_i=\max\{-\sigma\lambda_i,0\}$. Then
$X_{ij}=\sigma\sqrt{\pi_i\pi_j}(D_h)_{ij}$.
Each $\pi_i$ is nonzero for at most one sign, so averaging over $\sigma$
gives a factor $1/2$ per surviving summand. With $9/10$ in~\eqref{eq:minus} this gives $9/20$.
We chose $b$ so the three coefficients after scaling are at most $9/16,8/3,4$.

\smallskip
\noindent\emph{The constant and linear terms.}
Since $\sum_i\lambda_i^4=\tau$ and $\E_h(D_h)_{ii}=\ip d{f_i^2}$,
their combined contribution is at most
$9\tau/16+(8/3)\sum_i\lambda_i^4|\ip d{f_i^2}|$.
We compare one factor $\lambda_i^2$ with $\ip{Ud}{f_i^2}$ to obtain
differences $f_i(x)-f_i(y)$ that we can sum using Parseval.
Indeed, $K\one=Ud$ and $Kf_i=\lambda_i^2 f_i$ give
\[
 \ip{Ud}{f_i^2}-\lambda_i^2
 =\tfrac12\E_{x,y} K_{xy}(f_i(x)-f_i(y))^2 .
\]
The weight $(f_i(x)-f_i(y))^2/2$ has mean $1-(\E f_i)^2\le1$.
Apply Cauchy--Schwarz with this weight. Then use Parseval on $U(x,\cdot)-U(y,\cdot)$,
whose $i$th coefficient is $\lambda_i(f_i(x)-f_i(y))$. This gives
\[
 \sum_i\lambda_i^2(\ip{Ud}{f_i^2}-\lambda_i^2)^2
 \le\tfrac12\E_{x,y}K_{xy}^2\E_r(U_{xr}-U_{yr})^2
 =\E_{x,y}K_{xy}^2(1-K_{xy})=\tau-I .
\]
Also $\sum_i\lambda_i^2\ip g{f_i^2}^2\le\norm g_2^2$ since
$\ip g{f_i^2}^2\le\ip{g^2}{f_i^2}$ and $\sum_i\lambda_i^2 f_i(x)^2=K_{xx}=1$.
Split $\lambda_i^2$ as $(\lambda_i^2-\ip{Ud}{f_i^2})+\ip{Ud}{f_i^2}$.
Using the last estimate with $g=d$ and $g=Ud$, we obtain by
Cauchy--Schwarz with weights $\lambda_i^2$
\begin{equation}\label{eq:energy}
 \sum_i\lambda_i^4|\ip d{f_i^2}|
 \le\sqrt\eta\bigl(\sqrt{\tau-I}+\norm{Ud}_2\bigr).
\end{equation}

\noindent\emph{The quadratic term.}
In $\Tr(\Pi^2X^2)=\sum_{i,j}\pi_i^3\pi_j(D_h)_{ij}^2$ only pairs
with $\pi_i\pi_j>0$ contribute. We want a bound we can sum over
\emph{all} pairs and hence express in terms of the original kernels.
For a contributing pair, $\lambda_i$ and $\lambda_j$ have the same sign.
Symmetrizing in $i,j$ gives
\[
 4\frac{\pi_i^3\pi_j+\pi_j^3\pi_i}2
 =\frac{(\lambda_i+\lambda_j)^4-(\lambda_i-\lambda_j)^4}4
 \le\frac{(\lambda_i+\lambda_j)^4}4 .
\]
The operator $UD_hU+(KD_h+D_hK)/2$ has $(i,j)$ entry
$(\lambda_i+\lambda_j)^2(D_h)_{ij}/2$ and kernel $T+K_{xy}(U_{hx}+U_{hy})/2$.
Summing squared entries over all pairs and averaging over $h$
bounds the quadratic contribution by
\[
 \E_{h,x,y}\big(T+K_{xy}(U_{hx}+U_{hy})/2\big)^2=I+2J_1+(\tau+I)/2 .
\]
The quadratic term contributes $3I/2$, whereas~\eqref{eq:minus}
calls for $3I/4$. This explains the choice of $\tfrac34(\tau-I)$
when completing the first square in~\eqref{eq:energy}. The second
square supplies the term $6\norm{Ud}_2^2$. Together they give
\[
 \tfrac83\sqrt\eta\bigl(\sqrt{\tau-I}+\norm{Ud}_2\bigr)
 \le \tfrac34(\tau-I)+\tfrac{64}{27}\eta+6\norm{Ud}_2^2+\tfrac8{27}\eta .
\]
Adding the three contributions yields~\eqref{eq:minus}.

\pagebreak[3]
\noindent\emph{A different test for the largest eigenvalue.}
We now choose $G$ in~\eqref{eq:test} to recover the term $2J_1$
in~\eqref{eq:minus}. The constant test gives no $J_1$, whereas
$[F,K_{hx}]$ contains $2J_1$. This suggests including $K_{hx}$ in
the test. With a degree correction we take
\begin{equation}\label{eq:shortG}
 f(h,x,\sigma)=\sigma d_x+2K_{hx},\qquad G(h,x,\sigma)=1+\tfrac47 f(h,x,\sigma).
\end{equation}
We expand $\Rad(G)=2[F,G]-[G,G]$ and multiply by $7^3$ so that the
quadratic form below has integer coefficients. This gives
\[
 343(\Rad(G)-1)=343(\Rad(1)-1)+392[F-1,f]-112[f,f].
\]
Section~\ref{sec:products} gives the three terms on the right,
\begin{align*}
 \Rad(1)&=1+15\eta+4\mu^2+8\ip dc+2\tau,\\
 [F-1,f]
  &=\eta+2\mu^2+\ip{5d+3\mu\one}c+2\tau+12\norm{Ud}_2^2+2\norm c_2^2\\
  &\quad+4J_1+6\ip{d^2}{Ud}+2\Jd+3J_2,\\
 [f,f]&=\eta+4\ip dc+4\tau+4\norm{Ud}_2^2+\ip{d^2}{Ud}+4\Jd .
\end{align*}
\par\medskip
\noindent\emph{Removing the unwanted products.}
The test gives $(392/343)\cdot4J_1=(32/7)J_1$. We need to retain
$2J_1$ while eliminating $\Jd,J_2,\ip{d^2}{Ud}$. We do this by
subtracting a nonnegative quadratic form. The square of a symmetric
function first leaves $\Jd$ and $J_2$ with opposite coefficients.
Their difference occurs in the inner product of two alternating
functions, whose squared norms let us adjust the coefficients of
$J_1$ and $\ip{d^2}{Ud}$ separately.
Set $(x_1,x_2,x_3)=(h,x,y)$ and take $(i,j,k)$ cyclic in $(1,2,3)$.
With $u_i=U_{x_jx_k}$ and $p_i=K_{x_jx_k}$ define the symmetric function
\[
 H_0=4T+\sum_i(M_i+3N_i),\qquad
 M_i=(2u_i+u_j+u_k)p_i,\quad N_i=(1+3u_ju_k)d_{x_i},
\]
and the alternating functions
\[
 \sqrt6 H_1=\textstyle\sum_i(u_j-u_k)p_i,\qquad
 \sqrt6 H_2=\textstyle\sum_i(u_j-u_k)u_i d_{x_i}.
\]
The three diagonal integrals in each product coincide, as do the six off-diagonal ones. Thus
\begin{align*}
 \norm{H_1}_2^2&=\tau-I+2J_1-\norm c_2^2-\norm{Ud}_2^2,\\
 \ip{H_1}{H_2}&=\ip{\mu\one-d}c-J_2-\norm{Ud}_2^2+\ip{d^2}{Ud}+\Jd,\\
 \norm{H_2}_2^2&=\eta-\E d_x^4-\mu^2+2\ip{d^2}{Ud}-\norm{Ud}_2^2 .
\end{align*}
The diagonal parts are $\tau-I,\mu\E c_x-J_2,\eta-\E d_x^4$. In the middle line the rest is
\[
 \E(u_2-u_3)(u_3-u_1)p_1u_2d_x
 =\E(u_3-u_1-u_2+u_1u_2u_3)p_1d_x
 =\ip{d^2}{Ud}-\ip dc-\norm{Ud}_2^2+\Jd .
\]
For $\norm{H_0}_2^2$ use $\ip T{M_1}=2J_2+2J_1$, $\ip T{N_1}=\ip{d^2}{Ud}+3\Jd$ and the following products.
\[
\begin{array}{c|cc}
 & i=1\ \text{(three terms)} & i=2\ \text{(six terms)}\\ \hline
 \ip{M_1}{M_i}&6\tau+8\Jd+2I&5\norm{Ud}_2^2+5\norm c_2^2+6J_1\\
 \ip{M_1}{N_i}&2\mu\E c_x+8\norm{Ud}_2^2+6J_2&5\ip dc+\norm{Ud}_2^2+7\ip{d^2}{Ud}+3\Jd\\
 \ip{N_1}{N_i}&10\eta+6\E d_x^4&\mu^2+6\ip{d^2}{Ud}+9\norm{Ud}_2^2
\end{array}
\]
For example, $M_1N_2=p_1d_x(5u_1+u_2+7u_3+3u_1u_2u_3)$.

\noindent\emph{Choosing the coefficients.}
We now determine the quadratic form by matching the coefficients
of $\Jd,J_2,\ip{d^2}{Ud},J_1$, in that order. To make the first two
sum to zero, subtract $3\norm{H_0}_2^2$ from $343(\Rad(G)-1)$,
since $(336+1176)/(348+156)=3$. This gives
\[
 (336,1176,2240,1568)-3(348,156,648,84)=(-708,708,296,1316).
\]
The first two entries fix the coefficient of $\ip{H_1}{H_2}$ at $-708$.
To cancel $\ip{d^2}{Ud}$, give $\norm{H_2}_2^2$ coefficient $(296+708)/2=502$.
To retain $686J_1$, give $\norm{H_1}_2^2$ coefficient $(1316-686)/2=315$.
Collecting terms gives
\begin{align*}
343(\Rad(G)-1)
={}&3\norm{H_0}_2^2+315\norm{H_1}_2^2-708\ip{H_1}{H_2}+502\norm{H_2}_2^2\\
 &+653\tau+249I+686J_1+2277\norm{Ud}_2^2+16\E d_x^4\\
 &+4113\eta+2496\mu^2+2\ip{1504d+888\mu\one}c+1009\norm c_2^2 .
\end{align*}
It remains to check that the quadratic form we have subtracted
is nonnegative. This follows from $354^2\le315\cdot502$, since
the mixed coefficient is $-2\cdot354$.
Completing the square in $c$ bounds the last line below by $937\eta$, as
\[
 \norm{1504d+888\mu\one}_2^2
 =1504^2(\eta-\mu^2)+2392^2\mu^2
 \le1009(3176\eta+2496\mu^2).
\]
Finally, $653\tau+249I-343(15\tau/8+3I/4)
=(13\tau+66(\tau-I))/8\ge0$.
Since $937/343\ge8/3+1/16$, $686/343=2$ and $2277/343\ge6$,
inequality~\eqref{eq:test} gives~\eqref{eq:plus}, as required.
\end{proof}


\begin{thebibliography}{99}
\bibitem{Burr}
S.~A.~Burr and V.~Rosta, \href{https://doi.org/10.1002/jgt.3190040403}{\emph{On the Ramsey multiplicities of graphs---problems
and recent results}}, J.~Graph Theory \textbf{4} (1980), 347--361.

\bibitem{Erdos}
P.~Erd\H os, \emph{On the number of complete subgraphs contained in
certain graphs}, Magyar Tud.\ Akad.\ Mat.\ Kutat\'o Int.\ K\"ozl.\
\textbf{7} (1962), 459--464.

\bibitem{Goodman}
A.~W.~Goodman, \href{https://doi.org/10.1080/00029890.1959.11989408}{\emph{On sets of acquaintances and strangers at any
party}}, Amer.\ Math.\ Monthly \textbf{66} (1959), 778--783.

\bibitem{GLLV}
A.~Grzesik, J.~Lee, B.~Lidick\'y and J.~Volec,
\href{https://doi.org/10.1017/S0963548322000074}{\emph{On tripartite common graphs}},
Combin.\ Probab.\ Comput.\ \textbf{31} (2022), 907--923.

\bibitem{HHKNR}
H.~Hatami, J.~Hladk\'y, D.~Kr\'al', S.~Norine and A.~Razborov,
\href{https://doi.org/10.1017/S0963548312000107}{\emph{Non-three-colourable common graphs exist}},
Combin.\ Probab.\ Comput.\ \textbf{21} (2012), 734--742.

\bibitem{HJ}
R.~A.~Horn and C.~R.~Johnson, \emph{Matrix analysis}, second edition,
Cambridge University Press, Cambridge, 2013.

\bibitem{IKY}
S.~Im, T.~Kim and H.~Yang, \emph{Goodman-type lower bounds for odd cycles I:
The dense regime}, preprint (2026), \href{https://arxiv.org/abs/2610.18277}{arXiv:2610.18277}.

\bibitem{JST}
C.~Jagger, P.~\v{S}\v{t}ov\'{\i}\v{c}ek and A.~Thomason,
\href{https://doi.org/10.1007/BF01300130}{\emph{Multiplicities of subgraphs}}, Combinatorica \textbf{16} (1996), 123--141.

\bibitem{Kim}
T.~Kim, \emph{Goodman-type lower bounds for graph homomorphism densities},
preprint (2026), \href{https://arxiv.org/abs/2611.17885}{arXiv:2611.17885}.

\bibitem{KVW}
D.~Kr\'al', J.~Volec and F.~Wei,
\href{https://doi.org/10.1112/S0010437X24007681}{\emph{Common graphs with arbitrary chromatic number}},
Compos.\ Math.\ \textbf{161} (2025), 594--634.

\bibitem{Lovasz}
L.~Lov\'asz, \emph{Large networks and graph limits}, American Mathematical
Society Colloquium Publications, vol.~60, American Mathematical Society,
Providence, RI, 2012.

\bibitem{Ramsey}
F.~P.~Ramsey,
\href{https://doi.org/10.1112/plms/s2-30.1.264}{\emph{On a problem of formal logic}},
Proc.\ London Math.\ Soc.\ (2) \textbf{30} (1930), 264--286.

\bibitem{Raz}
A.~A.~Razborov, \href{https://doi.org/10.2178/jsl/1203350785}{\emph{Flag algebras}},
J.~Symbolic Logic \textbf{72} (2007), 1239--1282.

\bibitem{Sidorenko}
A.~Sidorenko, \emph{Randomness friendly graphs}, Random Structures Algorithms
\textbf{8} (1996), 229--241.

\bibitem{Thomason}
A.~Thomason, \href{https://doi.org/10.1112/jlms/s2-39.2.246}{\emph{A disproof of a conjecture of Erd\H os in Ramsey theory}},
J.~London Math.\ Soc.\ (2) \textbf{39} (1989), 246--255.
\end{thebibliography}
\end{document}